\documentclass[a4paper,12pt,reqno]{amsart}
\usepackage{amsfonts}
\usepackage{amsmath}
\usepackage{amssymb}
\usepackage[a4paper]{geometry}
\usepackage{mathrsfs}
\usepackage{csquotes}
\usepackage{enumitem}
\usepackage{dirtytalk}
\usepackage{comment}
\usepackage{nccmath}
\usepackage{xcolor}

\usepackage[colorlinks]{hyperref}
\numberwithin{equation}{section}
\theoremstyle{plain}
\newtheorem{thm}{Theorem}[section]

\newtheorem{cor}[thm]{Corollary}
\newtheorem{lem}[thm]{Lemma}

\theoremstyle{definition}
\newtheorem{defn}[thm]{Definition}
\newtheorem{rem}[thm]{Remark}
\newtheorem{ex}[thm]{Example}

\begin{document}

\title[Sharp lifespan estimates]
{Sharp lifespan estimates for weighted porous medium
and pseudo-parabolic equations with degenerate diffusion}

\author[K. Apseit]{Kuralay Apseit}
\address{
  Kuralay Apseit:
  \endgraf
  SDU University, Kaskelen, Kazakhstan
     \endgraf
  and
  \endgraf
  Institute of Mathematics and Mathematical Modeling, Kazakhstan
  \endgraf
  {\it E-mail address} {\rm kuralayapseit@gmail.com}
  }

\author[A. Dukenbayeva]{Aishabibi Dukenbayeva}
\address{
  Aishabibi Dukenbayeva:
  \endgraf
  KIMEP University, Almaty, Kazakhstan
     \endgraf
  {\it E-mail address} {\rm aishabibi.dukenbayeva@gmail.com}
  }



\begin{abstract}
We study lifespan estimates and global existence for
weighted doubly nonlinear porous medium equations and
nonlinear pseudo-parabolic equations on bounded domains.
The underlying diffusion operators are generated by
possibly degenerate vector fields and include the
Euclidean, Baouendi--Grushin and Heisenberg--Greiner
operators as particular cases. Under a weighted
Poincar\'e inequality, we derive explicit upper bounds
for the maximal existence time of nonnegative weak
solutions, improving the estimates obtained by the
standard concavity argument. Our results also cover
the critical power reactions $f(u)=cu^{\ell(p-1)}$
and $f(u)=cu^{p-1}$ for the porous medium and
pseudo-parabolic equations, respectively. For these reactions, we establish the optimality of
the multiplicative constants in the lifespan estimates
over the admissible class of weighted problems by
constructing explicit solutions attaining the bounds. We further
derive energy dissipation estimates and establish
global existence under an appropriate continuation
criterion. Under additional coercivity assumptions,
we obtain exponential and algebraic decay estimates.
\end{abstract}

     \maketitle

\section{Introduction}\label{sec:intro}

The standard form of the porous medium equation (PME) is
\begin{align}\label{simple pme}
    \partial_t u = \Delta u^\ell, \quad \ell \geq 1, 
\end{align}
where $u=u(x,t)\geq0$, $x\in\mathbb R^N$ and $t>0$.
The porous medium equation arises naturally in various
physical models
\cite{leibenzon1930motion,muskat1938flow,
zeldovich2002physics,gurtin1977diffusion}.
For $\ell>1$, its mathematical structure is characterized
by degeneracy and finite speed of propagation
\cite{dibenedetto1993degenerate,vazquez2007porous},
as well as scaling properties and self-similar solutions
\cite{barenblatt1996scaling}.

Explicit self-similar solutions describing the release
of heat from a point source were constructed by
Zel'dovich, Kompaneets and Barenblatt
\cite{zeldovich1950theory,barenblatt1952unsteady}
in the 1950s. These solutions were later obtained by Pattle
\cite{pattle1959diffusion} and are now known as
Barenblatt or Barenblatt--Pattle solutions. Since the foundational works of Zel'dovich, Kompaneets, Barenblatt and Pattle, the
theory has developed substantially and we refer the reader to \cite{vazquez2007porous, vazquez2006smoothing} for comprehensive accounts of the history and theory of the porous medium equation.

A natural generalization of \eqref{simple pme} is obtained by replacing the Laplacian with the $p$-Laplacian, leading to
\begin{align}\label{gen pme}
    \partial_t u = \operatorname{div}\left(|\nabla u^\ell|^{p-2}\nabla u^\ell\right), \quad \ell \geq 1, \quad p>1.
\end{align}
Equation \eqref{gen pme} involves two potential
sources of nonlinearity, associated with the power
$\ell$ and the $p$-Laplacian diffusion, and is commonly
referred to as a doubly nonlinear equation. In the special case $p=2$, $\ell=1$, equation \eqref{gen pme} reduces to the linear heat equation $\partial_{t}u=\Delta u$, while taking $p=2$ and $\ell > 1$ recovers the porous medium equation \eqref{simple pme}. For some of the most general forms of equations of type \eqref{gen pme}, we refer to the classical books \cite{dibenedetto1993degenerate, dibenedetto2011degenerate} and the references therein for a detailed overview.

A further and more general extension of the porous medium equation \eqref{gen pme}, which is of central interest to us, incorporates a forcing term on the right-hand side:
\begin{align}\label{gen gen pme}
\begin{cases}
  \partial_t u = \operatorname{div}\left(|\nabla u^\ell|^{p-2}\nabla u^\ell\right) + f(u) & \text{in } \Omega \times (0, \infty) \\
  u(x, 0) = u_0(x) & \text{in } \Omega,
\end{cases}
\end{align}
where $f(u)$ is a reaction term. For $\ell=1$ and $p=2$, equation \eqref{gen gen pme}
includes the classical reaction--diffusion models
introduced by Fisher \cite{fisher1937wave} and by
Kolmogorov, Petrovsky and Piskunov
\cite{kolmogorov1937etude} in 1937 in connection with
the propagation of advantageous genes in population
genetics.

In this paper, we consider bounded domains
$\Omega\subset\mathbb R^N$ with homogeneous Dirichlet
boundary conditions and independent spatial weights
$V(z)$ and $W(z)$ in the diffusion and reaction terms,
respectively. Let $\mathcal L$ denote the second-order
differential operator generated by the vector fields
introduced in Section~\ref{sec prem}. We investigate
finite-time blow-up and global existence for the
following weighted problem:
\begin{equation}\label{PME}
\begin{cases}
u_t - \operatorname{div}_\mathcal{L}\left(V(z)|\nabla_\mathcal{L}u^\ell|^{p-2} \nabla_\mathcal{L}u^\ell\right)  = W(z)f(u),
& (z,t) \in \Omega \times (0, \infty), \\
u(z,t)=0,
& (z,t) \in \partial \Omega \times (0, \infty), \\
u(z,0)=u_0(z)\geq 0,
& z \in \Omega.
\end{cases}
\end{equation}
Here $p\geq2$, $\ell\geq1$, and
$\Omega\subset\mathbb R^N$ is a bounded domain
with smooth boundary $\partial\Omega$. The weights
$V,W\in L_{\mathrm{loc}}^1(\Omega)$ are nonnegative,
and $f:\mathbb R\to\mathbb R$ is locally Lipschitz
continuous with $f(0)=0$ and $f(s)>0$ for $s>0$. The initial datum is assumed to satisfy
\[
u_0\in L^\infty(\Omega),
\qquad
u_0^\ell\in S_{V,W}^{1,p}(\Omega).
\]

In the Euclidean setting $V=W=1$ and
$\mathcal L=\Delta$, with $\ell=1$ and $p=2$,
Ball \cite{ball1977remarks} investigated blow-up
and nonexistence for nonlinear evolution equations,
including semilinear parabolic problems. Earlier, Levine \cite{levine1973nonexistence} considered the following formally parabolic equation:
\begin{align}\label{lavine}
\begin{cases}
  P \frac{du}{dt} = -A u + f(u(t)), & t \in [0, T), \\
  u(0) = u_0,
\end{cases}
\end{align}
where $P$ and $A$ are \say{positive} linear operators defined on a dense
subspace $D$ of a real Hilbert space. The function $f$ is
strongly continuous, satisfies $f(0)=0$, and has a Fr\'echet derivative
at each $x\in D$. A scalar-valued function
$F:D\to\mathbb{R}$ is defined by
\begin{align*}
F(x)
:=
\int_0^1
\langle f(r x),x\rangle\,dr,
\end{align*}
and satisfies
\begin{align*}
2(\alpha+1)F(x)
\leq
\langle x,f(x)\rangle
\end{align*}
for all $x\in D$, where $\alpha>0$ is fixed. The initial data $u_{0}$ is taken such that
\begin{align*}
F(u_0) > \frac{1}{2} \langle u_0, A u_0 \rangle.
\end{align*}
If the conditions above are satisfied, then any strongly differentiable solution to \eqref{lavine} blows up in the sense that both $\langle u, Pu \rangle$ and $\int_0^t \langle u, Pu \rangle \, d\eta$ are unbounded in $[0, T)$.

One might consider the conditions above on $f(u)$ to be somewhat strong. However, they are actually satisfied for a wide class of nonlinearities $f$ as shown in \cite[Section III]{levine1973nonexistence}. Furthermore, the results provide a clear indication of which parts of the data space cannot support global solutions to \eqref{lavine}.

The ideas of Levine were then further improved in the following works \cite{levine1974nonexistence, levine1974some, philippin2006remarks, ding2016blowup, bandle1998blowup, messaoudi2002note, chung2017condition, chung2018condition, sabitbek2024global, ruzhansky2023global, zhao1993existence}. For instance, in \cite{philippin2006remarks}, Philippin and Proytcheva have adapted the technique that Levine used in \cite{levine1973nonexistence} to equation \eqref{gen gen pme} with $p=2$ and $\ell=1$, which led to the following condition:
\begin{align*}
(2 + \epsilon) F(u) \leq u f(u), \quad u > 0,
\end{align*}
for some $\epsilon > 0$ and the initial data $u_0$ satisfies
\begin{align*}
  -\frac{1}{2} \int_{\Omega} |\nabla u_0(x)|^2 \, dx + \int_{\Omega} F(u_0(x)) \, dx > 0,
\end{align*}
where $F(u) = \int_0^u f(s) \, ds$. Related results for $p>2$ were obtained in
\cite{zhao1993existence,messaoudi2002note}.

An important refinement of the concavity method was
introduced by Chung and Choi
\cite{chung2017condition,chung2018condition}, who
incorporated the first Dirichlet eigenvalue into the
structural condition on the reaction term. This
approach was subsequently developed for doubly
nonlinear porous medium equations
\cite{sabitbek2024global}, stratified Lie groups
\cite{ruzhansky2023global}, fractional operators
\cite{jabbarkhanov2025blow,jabbarkhanov2025global},
and Baouendi--Grushin operators
\cite{suragan2023sharp,dukenbayeva2024global,
dukenbayeva2025global,apseit2025sharp}.

For porous medium equations with a spatially weighted
source, Di, Chen and Song \cite{di2020some} established
finite-time blow-up criteria and quantitative estimates
for the blow-up time. Their analysis also illustrates
the usefulness of differential inequalities involving
quotients of energy functionals.

In the Euclidean setting, Li and Xie
\cite{li2003blow} investigated the critical power
reaction for the $p$-Laplacian parabolic equation
and established the role of the first Dirichlet
eigenvalue in determining global existence and
finite-time blow-up.

For nonlinear pseudo-parabolic equations, Ruzhansky,
Sabitbek and Torebek \cite{ruzhansky2023global}
obtained global existence and blow-up results on
stratified Lie groups. More recently, Wu, Yang and Gao
\cite{wu2024blow} studied blow-up, decay and lifespan
estimates for the Euclidean pseudo-parabolic equation
with $p$-Laplacian diffusion and a power source.

Motivated by these developments, we consider a common
framework in which both the diffusion and reaction
terms carry spatial weights and the underlying
differential structure is generated by a family of
possibly degenerate vector fields. In addition to
\eqref{PME}, we study the weighted nonlinear
pseudo-parabolic equation
\begin{equation}\label{PPE}
\begin{cases}
u_t
- \mathcal{L} u_t
- \operatorname{div}_{\mathcal{L}}(V(z) |\nabla_{\mathcal{L}}u|^{{p-2}}\nabla_{\mathcal{L}}u)
= W(z)f(u),
& (z,t) \in \Omega \times (0, \infty), \\
u(z,t)=0,
& (z,t) \in \partial \Omega \times (0, \infty), \\
u(z,0)=u_0(z)\geq 0,
& z \in \Omega.
\end{cases}
\end{equation}
Here, $V$, $W$, $f$, $p$, and $\Omega$ satisfy the same assumptions as
for problem \eqref{PME}. In addition, the initial datum satisfies
\[
u_0\in
L^\infty(\Omega)
\cap S_{V,W}^{1,p}(\Omega)
\cap S_{\mathcal{L},0}^{1,2}(\Omega).
\]

Our main contribution is the derivation of improved
lifespan estimates for both \eqref{PME} and \eqref{PPE}
under a common weighted Poincar\'e inequality.
The framework allows independent weights in the
diffusion and reaction terms and does not require
the optimal weighted Poincar\'e constant to be attained.
It includes the Euclidean, Baouendi--Grushin and
Heisenberg--Greiner operators as particular cases.

By exploiting differential inequalities for suitable
energy quotients, we obtain improved upper bounds
for the maximal existence time. Under the common
assumptions, these bounds are less than one tenth
of the corresponding bounds obtained by the
time-integrated concavity argument. The resulting criteria also cover the
critical power reactions $f(u)=cu^{\ell(p-1)}$
for \eqref{PME} and $f(u)=cu^{p-1}$ for \eqref{PPE}.
For these reactions, we establish the optimality
of the multiplicative constants in the lifespan
estimates by constructing explicit weighted examples
for which equality is attained.

We also derive energy dissipation estimates under
complementary assumptions on the reaction term.
These estimates yield global existence whenever
the corresponding continuation criterion holds
and provide quantitative decay rates under additional
coercivity assumptions.

The paper is organized as follows. Section~\ref{sec prem}
introduces the differential operators, weighted function
spaces and a sufficient condition for the weighted
Poincar\'e inequality. Sections~\ref{sec porous medium}
and~\ref{sec pseudo-parabolic} present the lifespan,
sharpness and decay results for the porous medium
and pseudo-parabolic equations, respectively.
Section~\ref{sec proofs} contains the proofs of the
main theorems.

\section{Preliminaries}\label{sec prem}

In this section, we collect the necessary notation and preliminary results, beginning
with the framework of degenerate elliptic differential operators. Throughout the paper, $C$ denotes a positive constant whose value may change from one occurrence to another. We denote by
$\mathcal{I}_{k}$ the identity matrix of order $k$ and by $|\cdot|$ the standard
Euclidean norm. Let $\mu:=\left(\mu_{ij}\right)$, $i=1,\ldots,s$,
$j=1,\ldots,N$, be an $s\times N$ matrix whose entries $\mu_{ij}$ and
$\frac{\partial}{\partial z_{j}}\mu_{ij}$ belong to $C(\mathbb{R}^N)$. We define
the vector fields
\begin{align*}
X_{i}:=\sum^{N}_{j=1}\mu_{ij}(z)\frac{\partial}{\partial z_{j}}, \quad i=1,\ldots,s,
\end{align*}
and the horizontal gradient
\begin{align*}
\nabla_{\mathcal{L}}:=\mu\nabla,
\end{align*}
where $\nabla$ denotes the standard Euclidean gradient in $\mathbb{R}^N$. The formal
adjoint of $X_{i}$ is given by
\begin{align*}
X^{*}_{i}:=-\sum_{j=1}^{N}\frac{\partial}{\partial z_{j}}\left(\mu_{ij}(z) \ \cdot \ \right),
\end{align*}
and we set $\nabla^{*}_{\mathcal{L}}:=\left(X^{*}_{1},\ldots,X^{*}_{s}\right)$.
For a vector field $G=(G_1,\ldots,G_s)$, the
horizontal divergence is defined by
\[
\operatorname{div}_{\mathcal L}G
:=-\sum_{i=1}^s X_i^*G_i
=-\nabla_{\mathcal L}^*\cdot G
=\operatorname{div}(\mu^T G),
\]
which gives rise to the linear second-order differential operator
\begin{align*}
\mathcal{L}:=-\nabla^{*}_{\mathcal{L}}\cdot\nabla_{\mathcal{L}}.
\end{align*}
For $1<p<\infty$, the associated quasilinear second-order degenerate elliptic operator
is defined by
\begin{align*}
\mathcal{L}_{p}u:=-\nabla^{*}_{\mathcal{L}}\cdot\left(|\nabla_{\mathcal{L}}u|^{p-2}
\nabla_{\mathcal{L}}u\right).
\end{align*}
Finally, the product rule for the horizontal gradient of two scalar functions $f$
and $g$ reads
\begin{align*}
\nabla_{\mathcal{L}}(fg)=\nabla_{\mathcal{L}}(f)\,g+f\,\nabla_{\mathcal{L}}(g).
\end{align*}
We also define the following weighted Sobolev space on an open set
$\Omega\subseteq\mathbb{R}^N$:
\begin{align*}
S_{V,W}^{1,p}(\Omega) := \overline{C_0^\infty(\Omega)}^{\|\cdot\|_{V,W}},
\end{align*}
where $V(z) \geq 0$ and $W(z) \geq 0$ almost everywhere in $\Omega$, and assume that the following expression is a norm on $C_0^{\infty}(\Omega)$:
\begin{align*}
\|u\|_{V,W} := \left(\int_\Omega V(z)|\nabla_{\mathcal{L}} u|^p dz + \int_\Omega W(z)|u|^p dz\right)^{1/p}.
\end{align*}
We assume that $S_{V,W}^{1,p}(\Omega)$ can be
identified with a space of measurable functions
having a well-defined weighted horizontal gradient.
Our main results rely on the weighted Poincar\'e
inequality
\begin{equation}\label{spectral-assumption}
\int_\Omega V|\nabla_{\mathcal L}v|^p\,dz
\geq\lambda\int_\Omega W|v|^p\,dz,
\qquad v\in S_{V,W}^{1,p}(\Omega),
\end{equation}
for some $\lambda>0$.

When $W\not\equiv0$, the optimal constant in
\eqref{spectral-assumption} is given by
\[
\lambda_{V,W}:=
\inf_{\substack{v\in S_{V,W}^{1,p}(\Omega)\\
\int_\Omega W|v|^p\,dz>0}}
\frac{\displaystyle\int_\Omega V|\nabla_{\mathcal L}v|^p\,dz}
{\displaystyle\int_\Omega W|v|^p\,dz}.
\]
The infimum need not be attained.

\begin{ex}\label{ex-eucl}
Taking $\mu=\mathcal{I}_{N}$ recovers the standard gradient $\nabla_{\mathcal{L}}=\nabla$,
the Laplacian $\mathcal{L}=\Delta$ and the $p$-Laplacian $\mathcal{L}_{p}=\Delta_{p}$.
\end{ex}

\begin{ex}\label{ex-grushin}
Split $\mathbb{R}^N$ as $z=(x,y)\in\mathbb{R}^{m}\times\mathbb{R}^{k}$ with $m,k\geq1$, $m+k=N$ and $\gamma\geq0$. Setting
\begin{align*}
\mu=\left(
\begin{array}{cc}
\mathcal{I}_m & 0 \\
0 & |x|^{\gamma} \mathcal{I}_k
\end{array}
\right),
\end{align*}
one obtains the subelliptic gradient
$\nabla_{\mathcal{L}}=\left(\nabla_{x},|x|^{\gamma}\nabla_{y}\right)$, where
$\nabla_{x}$ and $\nabla_{y}$ denote the gradients in $x$ and $y$, respectively.
The corresponding linear operator $\mathcal{L}=\Delta_{x}+|x|^{2\gamma}\Delta_{y}$
is the Baouendi--Grushin operator. Note that setting $\gamma=0$ recovers
the Euclidean setting of Example~\ref{ex-eucl}.
\end{ex}

\begin{ex}
Let $z=(x,y,\tilde{y})\in\mathbb{R}^{n}\times\mathbb{R}^{n}\times\mathbb{R}$,
and define
\[
\rho:=|(x,y)|.
\]
Assume that $\gamma\geq1$. Define
\begin{align*}
\mu=
\begin{pmatrix}
\mathcal{I}_n & 0 & 2\gamma y \rho^{2\gamma-2} \\
0 & \mathcal{I}_n & -2\gamma x \rho^{2\gamma-2}
\end{pmatrix},
\end{align*}
which yields the vector fields
\begin{align*}
X_i =\frac{\partial}{\partial x_i} + 2\gamma y_i \rho^{2\gamma-2} \frac{\partial}{\partial \tilde{y}},
\qquad
Y_i = \frac{\partial}{\partial y_i} - 2\gamma x_i \rho^{2\gamma-2} \frac{\partial}{\partial \tilde{y}},
\qquad i=1,\ldots,n.
\end{align*}
When $\gamma=1$, the operator $\mathcal{L}$ coincides with the sub-Laplacian on the
Heisenberg group $\mathbb{H}^{n}$, while for $\gamma>1$ it becomes the Greiner
operator (see \cite{greiner1979fundamental}).
\end{ex}

We recall a sufficient condition for the weighted
Poincar\'e inequality \eqref{spectral-assumption}.

\begin{lem}\label{lem:weighted-hardy}
Let $1<p<\infty$ and let $V,W\in L_{\mathrm{loc}}^1(\Omega)$
be nonnegative. Suppose that there exist $\lambda>0$
and a positive function $\phi\in C^1(\Omega)$ satisfying
\[
-\operatorname{div}_{\mathcal L}
\left(V|\nabla_{\mathcal L}\phi|^{p-2}
\nabla_{\mathcal L}\phi\right)
=\lambda W\phi^{p-1}
\]
in the distributional sense in $\Omega$.
Then \eqref{spectral-assumption} holds.
\end{lem}

\begin{proof}
For $v\in C_0^\infty(\Omega)$, the assertion follows
by discarding the nonnegative remainder term in
\cite[Theorem~3.3]{shaimerdenov2026sharp}.
The conclusion extends to $S_{V,W}^{1,p}(\Omega)$
by density.
\end{proof}

\begin{rem}
For $p\geq2$, the corresponding weighted inequality
was established in
\cite[Theorem~1.2]{cossetti2025unified}.
The existence of a positive function $\phi$ provides
one way to verify \eqref{spectral-assumption}.
Our main results require only the inequality itself.
\end{rem}

\begin{ex}[Weighted Baouendi--Grushin operators]
Let $\Omega$ be the unit ball in
$\mathbb R^m\times\mathbb R^k$, and consider the
Baouendi--Grushin gradient
\[
\nabla_\gamma=(\nabla_x,|x|^\gamma\nabla_y),
\qquad \gamma>0,
\]
with the weights
\[
V(x,y)=1+|x|^2,
\qquad
W(x,y)=1+|y|^2.
\]
For every $v\in C_0^\infty(\Omega)$, the
one-dimensional Poincar\'e inequality in the
$x_1$-direction gives
\begin{align*}
\int_\Omega |v|^p\,dz
&\leq 2^p\int_\Omega
|\partial_{x_1}v|^p\,dz\\
&\leq 2^p\int_\Omega V|\nabla_\gamma v|^p\,dz.
\end{align*}
Since $W\leq2$ in $\Omega$, it follows that
\[
\int_\Omega W|v|^p\,dz
\leq 2^{p+1}\int_\Omega V|\nabla_\gamma v|^p\,dz.
\]
Consequently, \eqref{spectral-assumption} holds
with $\lambda=2^{-p-1}$, and the inequality
extends to $S_{V,W}^{1,p}(\Omega)$ by density.

Moreover, for $p\geq2$ and $\ell\geq1$, combining
the preceding one-dimensional Poincar\'e inequality
with H\"older's inequality gives
\[
\int_\Omega V|\nabla_\gamma v|^p\,dz
\geq 2^{-p}|\Omega|^{1-\frac{p\ell}{\ell+1}}
\left(\int_\Omega |v|^{(\ell+1)/\ell}\,dz
\right)^{\frac{p\ell}{\ell+1}}.
\]
For the pseudo-parabolic problem, the same
one-dimensional inequality gives
\[
\int_\Omega |v|^2\,dz
\leq4\int_\Omega|\nabla_\gamma v|^2\,dz.
\]
Hence, for $p\geq2$,
\[
\int_\Omega V|\nabla_\gamma v|^p\,dz
\geq 5^{-p/2}|\Omega|^{1-p/2}
\left(\int_\Omega
\left(|v|^2+|\nabla_\gamma v|^2\right)\,dz
\right)^{p/2}.
\]
Thus, both the weighted Poincar\'e inequality
and the additional coercivity assumptions
required for the decay estimates are satisfied.
\end{ex}
Throughout the paper, a nonnegative function $u$ is
called a local weak solution of \eqref{PME} or
\eqref{PPE} on $[0,T_{\max})$ if it is a weak solution
on $(0,T)$ for every $0<T<T_{\max}$ in the sense of
the corresponding definition below. The interval
$[0,T_{\max})$ is called maximal if the solution
cannot be extended beyond $T_{\max}$.

\section{Nonlinear porous medium equation}\label{sec porous medium}

In this section, we establish finite-time blow-up and global-existence
results for nonnegative weak solutions to the doubly nonlinear porous medium equation \eqref{PME}. We begin by defining the notion of a weak solution in the weighted energy space $S_{V,W}^{1,p}(\Omega)$ and establishing the corresponding energy identity
and energy inequality.

\begin{defn}
Let $T>0$. A nonnegative function $u(z,t)$ is called a weak solution of the problem \eqref{PME} on $\Omega \times (0, T)$ if
\begin{align*}
u &\in L^\infty(\Omega \times (0,T)), \quad
u^\ell \in L^p(0,T; S_{V,W}^{1,p}(\Omega)),\\
u_t &\in L^2(\Omega \times (0,T)), \quad
Wf(u)\in L^2(\Omega \times (0,T)),
\end{align*}
and $u(\cdot, t) \rightarrow u_0$ in $L^{\ell+1}(\Omega)$ as $t \downarrow 0$, and $u$ satisfies the following weak formulation:
\begin{multline}\label{def eq pme}
\int_0^T \int_\Omega u_\tau \psi \, dz d\tau
+ \int_0^T \int_\Omega V(z)|\nabla_\mathcal{L} u^\ell|^{p-2}\nabla_\mathcal{L} u^\ell \cdot \nabla_\mathcal{L} \psi \, dz d\tau
\\= \int_0^T \int_\Omega W(z)f(u)\psi \, dz d\tau
\end{multline}
for every
\[
\psi\in L^p(0,T;S_{V,W}^{1,p}(\Omega))
\cap L^2(\Omega\times(0,T)).
\]

\end{defn}

Throughout this section, we write
\begin{equation}\label{potential-pme}
F(s):=\frac{p\ell}{\ell+1}
\int_0^s r^{\ell-1}f(r)\,dr,
\qquad s\geq0.
\end{equation}

\begin{lem}\label{lem:pme_energy_ineq}
Let $u$ be a nonnegative weak solution of
\eqref{PME} on $(0,T)$. Assume that
$u_0\in L^\infty(\Omega)$ and
$u_0^\ell\in S_{V,W}^{1,p}(\Omega)$.
For part \textnormal{(ii)}, assume additionally that
\[
\int_\Omega WF(u_0)\,dz<\infty.
\]
Then the map

\[
t\longmapsto\int_{\Omega}u^{\ell+1}(z,t)\,dz
\]
is absolutely continuous on $[0,T]$. Moreover,

\noindent\textnormal{(i)} For every $t\in[0,T]$,
\begin{align*}
&\frac{1}{\ell+1}
\int_\Omega\left(u^{\ell+1}(t)-u_0^{\ell+1}\right)\,dz\\
&\qquad=
\int_0^t\int_\Omega
\left[-V|\nabla_{\mathcal L}u^\ell|^p
+Wu^\ell f(u)\right]\,dz\,d\tau.
\end{align*}

\noindent\textnormal{(ii)} For almost every $t\in(0,T)$,
\begin{align*}
&\frac{p\ell}{\ell+1}
\int_0^t\int_\Omega u^{\ell-1}u_\tau^2\,dz\,d\tau\\
&\qquad\leq
\frac1{\ell+1}\int_\Omega V
\left(|\nabla_{\mathcal L}u_0^\ell|^p
-|\nabla_{\mathcal L}u^\ell(t)|^p\right)\,dz\\
&\qquad\quad+\int_\Omega W\bigl(F(u(t))-F(u_0)\bigr)\,dz.
\end{align*}

\end{lem}
\begin{proof}[\textbf{Proof of Lemma \ref{lem:pme_energy_ineq}}]
Fix $t\in(0,T)$ and take
\[
\psi(z,\tau)
=
u^\ell(z,\tau)\chi_{(0,t)}(\tau)
\]
in the weak formulation \eqref{def eq pme}. Then
\begin{align*}
\int_0^t\int_{\Omega}u_\tau u^\ell\,dz\,d\tau
+
\int_0^t\int_{\Omega}
V(z)|\nabla_{\mathcal{L}}u^\ell|^p\,dz\,d\tau
=
\int_0^t\int_{\Omega}
W(z)u^\ell f(u)\,dz\,d\tau.
\end{align*}
Since
\[
u_\tau u^\ell
=
\frac{1}{\ell+1}(u^{\ell+1})_\tau,
\]
integration over $(0,t)$ gives part \textnormal{(i)}.

For part \textnormal{(ii)}, set $v=u^\ell$ and
$v_0=u_0^\ell$. Since $u\in L^\infty(\Omega\times(0,T))$
and $u_t\in L^2(\Omega\times(0,T))$, we have
\[
v\in H^1(0,T;L^2(\Omega)),
\qquad
v_t=\ell u^{\ell-1}u_t.
\]

Extend $v$ to negative times by setting
$v(\tau)=v_0$ for $\tau<0$. For $h>0$, define
the backward difference quotient
\[
D_hv(\tau):=\frac{v(\tau)-v(\tau-h)}{h}.
\]
For every fixed $h>0$, the function
\[
\psi=\frac{p}{\ell+1}D_hv\,\chi_{(0,t)}
\]
is an admissible test function in \eqref{def eq pme}.
Consequently,
\begin{align*}
&\frac{p}{\ell+1}
\int_0^t\int_\Omega u_\tau D_hv\,dz\,d\tau\\
&\quad+
\frac{p}{\ell+1}
\int_0^t\int_\Omega
V|\nabla_{\mathcal L}v|^{p-2}
\nabla_{\mathcal L}v\cdot\nabla_{\mathcal L}D_hv
\,dz\,d\tau\\
&=
\frac{p}{\ell+1}
\int_0^t\int_\Omega Wf(u)D_hv\,dz\,d\tau.
\end{align*}

By the convexity inequality
\[
p|\xi|^{p-2}\xi\cdot(\xi-\eta)
\geq|\xi|^p-|\eta|^p,
\]
we obtain, for $0<h<t$,
\begin{align*}
&\frac{p}{\ell+1}
\int_0^t\int_\Omega u_\tau D_hv\,dz\,d\tau\\
&\quad+
\frac{1}{(\ell+1)h}
\int_{t-h}^{t}\int_\Omega V
\left(|\nabla_{\mathcal L}v(\tau)|^p
-|\nabla_{\mathcal L}v_0|^p\right)\,dz\,d\tau\\
&\leq
\frac{p}{\ell+1}
\int_0^t\int_\Omega Wf(u)D_hv\,dz\,d\tau.
\end{align*}

Since $D_hv\to v_t$ strongly in
$L^2(\Omega\times(0,t))$, letting $h\downarrow0$
and applying the Lebesgue differentiation theorem
yield, for almost every $t\in(0,T)$,
\begin{align*}
&\frac{p\ell}{\ell+1}
\int_0^t\int_\Omega u^{\ell-1}u_\tau^2\,dz\,d\tau\\
&\quad+\frac1{\ell+1}\int_\Omega V
\left(|\nabla_{\mathcal L}v(t)|^p
-|\nabla_{\mathcal L}v_0|^p\right)\,dz\\
&\leq
\frac{p\ell}{\ell+1}
\int_0^t\int_\Omega
Wu^{\ell-1}f(u)u_\tau\,dz\,d\tau.
\end{align*}

Since $u$ is bounded and both $Wf(u)$ and $u_t$
belong to $L^2(\Omega\times(0,T))$, we have
\[
Wu^{\ell-1}f(u)u_t\in L^1(\Omega\times(0,T)).
\]
Thus, the chain rule and Fubini's theorem give
\[
\frac{p\ell}{\ell+1}
\int_0^t\int_\Omega
Wu^{\ell-1}f(u)u_\tau\,dz\,d\tau
=
\int_\Omega W\bigl(F(u(t))-F(u_0)\bigr)\,dz.
\]
This proves part \textnormal{(ii)}.
\end{proof}

\subsection{Blow-up solutions of the doubly nonlinear PME}

\begin{thm}\label{app_thm1}
Let $p\geq2$, $\ell\geq1$, and let
$\Omega\subset\mathbb R^N$ be a bounded domain.
Suppose that the nonnegative weights $V,W$ satisfy
\eqref{spectral-assumption} for some $\lambda>0$.

Assume that
\begin{equation}\label{cond1 blowup1}
\alpha F(s)\leq s^\ell f(s)+\beta s^{p\ell}
+\alpha\theta,\qquad s>0,
\end{equation}
where $F$ is defined in \eqref{potential-pme} and
\[
\alpha\geq\ell+1,\qquad p\ell\alpha>(\ell+1)^2,
\]
\[
0\leq\beta\leq\lambda\frac{\alpha-\ell-1}{\ell+1},
\qquad\theta\geq0.
\]

If $\theta>0$, assume additionally that
$W\in L^1(\Omega)$.

Let $u_0\geq0$ satisfy
\[
u_0\in L^\infty(\Omega),\qquad
u_0^\ell\in S_{V,W}^{1,p}(\Omega),
\]
and
\[
J(0):=
\int_\Omega W(F(u_0)-\theta)\,dz
-\frac1{\ell+1}\int_\Omega V
|\nabla_{\mathcal L}u_0^\ell|^p\,dz>0,
\]
where the initial energy is finite.

Let $u$ be a nonnegative local weak solution of
\eqref{PME} on its maximal interval of existence $[0,T_{\max})$.

Then $T_{\max}<\infty$ and
\begin{equation}\label{improved-pme-time}
T_{\max}\leq
\frac{(\ell+1)\displaystyle\int_\Omega u_0^{\ell+1}\,dz}
{\alpha\bigl(p\ell\alpha-(\ell+1)^2\bigr)J(0)}.
\end{equation}
\end{thm}
\begin{rem}
In the Euclidean setting $\mu=\mathcal I_N$ and
$V=W=1$, choosing $\lambda=\lambda_{1,p}$ relates
Theorem~\ref{app_thm1} to the blow-up criteria of
Chung and Choi \cite{chung2018condition} for $\ell=1$
and Sabitbek and Torebek
\cite[Theorem~2.1]{sabitbek2024global} for $\ell\geq1$.

Indeed, the potential used in
\cite[Theorem~2.1]{sabitbek2024global} is
$\frac{\ell+1}{p}F$. Replacing the parameters
$\alpha$ and $\theta$ in that theorem by
$\frac{p\alpha}{\ell+1}$ and
$\frac{\ell+1}{p}\theta$, respectively, gives
the same structural and initial energy conditions
within the common parameter range. In the setting of stratified Lie groups with
$V=W=1$, choosing the horizontal gradient and
the Poincar\'e constant used in
\cite[Theorem~2.1]{ruzhansky2023global}
recovers the structural blow-up conditions
considered there. Our formulation allows more
general weighted Poincar\'e inequalities and
provides a smaller upper bound for the maximal
existence time under the common assumptions.

For the Baouendi--Grushin gradient of
Example~\ref{ex-grushin} and $V=W=1$, the structural
assumptions in Theorem~\ref{app_thm1} include those
of \cite[Theorem~4.1]{apseit2025sharp} within the
common parameter range. The present result allows
independent spatial weights and gives a strictly
smaller upper bound for the maximal existence time.
For $p=2$, the corresponding setting was investigated
in \cite[Theorem~1.3]{dukenbayeva2024global} and,
when $\ell=1$, in
\cite[Theorem~1.5]{suragan2023sharp}.
\end{rem}
\begin{rem}
Writing $q=p\ell\alpha/(\ell+1)^2>1$, the
time-integrated concavity argument used in
\cite[Theorem~2.1]{ruzhansky2023global}
and \cite[Theorem~4.1]{apseit2025sharp} gives, under
the corresponding assumptions, the upper bound
\[
\frac{q}{(\sqrt q-1)^2}
\frac{\displaystyle\int_\Omega u_0^{\ell+1}\,dz}
{\alpha(\ell+1)J(0)}.
\]
The right-hand side of \eqref{improved-pme-time}
is smaller by the multiplicative factor
\[
\frac{\sqrt q-1}{q(\sqrt q+1)}<1.
\]
Moreover, an elementary maximization yields
\[
\sup_{q>1}\frac{\sqrt q-1}{q(\sqrt q+1)}
=\left(\frac{\sqrt5-1}{2}\right)^5
<\frac{1}{10}.
\]
Hence, the right-hand side of \eqref{improved-pme-time}
is less than one tenth of the corresponding concavity
bound for every $q>1$.

In the Euclidean setting $\mu=\mathcal I_N$, for
$p=2$, $\ell>1$, $V=1$, and
$\alpha=\ell+1$, $\beta=\theta=0$, the lifespan
estimate \eqref{improved-pme-time} agrees with
the estimate in \cite[Theorem~1]{di2020some}
under the corresponding assumptions.
The present result extends this estimate to
nonlinear degenerate diffusion, independent
diffusion and reaction weights, and more
general structural conditions on $f$.
\end{rem}

\subsection{Global existence of solutions of the doubly nonlinear PME}

\allowdisplaybreaks
\begin{thm}\label{app thm2}
Let $p\geq2$, $\ell\geq1$, and let
$\Omega\subset\mathbb R^N$ be a bounded domain.
Suppose that the nonnegative weights $V,W$ satisfy
\eqref{spectral-assumption} for some $\lambda>0$.

Assume that
\begin{equation}\label{cond1 global1}
s^\ell f(s)\leq\beta s^{p\ell},
\qquad s>0,
\end{equation}
where $0\leq\beta\leq\lambda$.

Let $u_0\geq0$ satisfy
\[
u_0\in L^\infty(\Omega),
\qquad
u_0^\ell\in S_{V,W}^{1,p}(\Omega),
\]
and let $u$ be a nonnegative local weak solution
of \eqref{PME} on its maximal interval
$[0,T_{\max})$.

Then, for every $t\in[0,T_{\max})$,
\begin{align}\label{global-dissipation-pme}
&\int_\Omega u^{\ell+1}(z,t)\,dz
\nonumber\\
&\quad+(\ell+1)\left(1-\frac{\beta}{\lambda}\right)
\int_0^t\int_\Omega V
|\nabla_{\mathcal L}u^\ell|^p\,dz\,d\tau
\nonumber\\
&\qquad\leq
\int_\Omega u_0^{\ell+1}\,dz.
\end{align}

If, in addition, the solution satisfies the
continuation criterion
\begin{equation}\label{blowup criterion}
T_{\max}<\infty
\quad\Longrightarrow\quad
\limsup_{t\uparrow T_{\max}}
\int_\Omega u^{\ell+1}(z,t)\,dz=\infty,
\end{equation}
then $T_{\max}=\infty$.
\end{thm}
\begin{rem}
The lifespan estimate \eqref{improved-pme-time}
and the dissipation estimate
\eqref{global-dissipation-pme} hold independently
of the continuation criterion \eqref{blowup criterion}.
When this criterion is available, finite maximal
lifespan implies unboundedness of the
$L^{\ell+1}(\Omega)$-norm, while boundedness of
this norm guarantees global existence.
\end{rem}

\begin{rem}
In the Euclidean setting $\mu=\mathcal I_N$ and
$V=W=1$, the optimal constant $\lambda_{V,W}$
coincides with the first Dirichlet eigenvalue
$\lambda_{1,p}$ of the $p$-Laplacian.
The corresponding Baouendi--Grushin and
Heisenberg--Greiner problems are obtained by choosing
the vector fields described in Section~\ref{sec prem}.
\end{rem}

We next consider the critical power reaction, for
which the diffusion and reaction terms have the
same homogeneity.

\begin{cor}[Critical power reaction]
\label{cor:critical-pme}
Let $p\geq2$, $\ell\geq1$, and suppose that
$p\ell>\ell+1$. Assume that
$0<\lambda_{V,W}<\infty$ and
\[
f(s)=cs^{\ell(p-1)},\qquad s\geq0,
\]
where $c>0$. Let $u_0\geq0$ satisfy
$u_0\in L^\infty(\Omega)$ and
$u_0^\ell\in S_{V,W}^{1,p}(\Omega)$.

\begin{enumerate}[label=\textnormal{(\roman*)}]
\item If $c\leq\lambda_{V,W}$, then every nonnegative
local weak solution satisfies
\[
\int_\Omega u^{\ell+1}(z,t)\,dz
\leq\int_\Omega u_0^{\ell+1}\,dz
\]
throughout its interval of existence. In particular,
the solution is global whenever
\eqref{blowup criterion} holds.

\item If the initial datum satisfies
\[
c\int_\Omega Wu_0^{p\ell}\,dz
>\int_\Omega V|\nabla_{\mathcal L}u_0^\ell|^p\,dz,
\]
which necessarily implies $c>\lambda_{V,W}$,
then every nonnegative local weak solution has
finite maximal existence time and satisfies

\[
T_{\max}\leq
\frac{\displaystyle\int_\Omega u_0^{\ell+1}\,dz}
{(p\ell-\ell-1)
\displaystyle\int_\Omega
\left(cWu_0^{p\ell}
-V|\nabla_{\mathcal L}u_0^\ell|^p\right)\,dz}.
\]
\end{enumerate}
\end{cor}

\begin{proof}
Part \textnormal{(i)} follows from
Theorem~\ref{app thm2} with $\beta=c$ and
$\lambda=\lambda_{V,W}$.

For part \textnormal{(ii)}, observe that
\[
F(s)=\frac{c}{\ell+1}s^{p\ell}.
\]
Hence \eqref{cond1 blowup1} holds with equality for
\[
\alpha=\ell+1,\qquad\beta=\theta=0.
\]
Moreover,
\[
J(0)=\frac1{\ell+1}\int_\Omega
\left(cWu_0^{p\ell}
-V|\nabla_{\mathcal L}u_0^\ell|^p\right)\,dz>0.
\]
The conclusion follows from
Theorem~\ref{app_thm1}.
\end{proof}

\begin{ex}[Sharpness of the lifespan estimate]
\label{ex:sharp-pme}
Let $\Omega=(0,\pi)$, $\mathcal L=\Delta$, $V=1$,
$p\geq2$, $\ell\geq1$, and $p\ell>\ell+1$.
Set
\[
\varphi(x)=\sin x
\]
and define
\[
W(x):=
\frac{\varphi(x)^{1/\ell}
+(p-1)|\cos x|^{p-2}\varphi(x)}
{\varphi(x)^{p-1}},
\]
where $|\cos x|^0=1$ when $p=2$.
Consider the reaction
\[
f(s)=s^{\ell(p-1)},\qquad s\geq0.
\]

Since $\sin x$ is comparable to the distance
$d(x)=\min\{x,\pi-x\}$ from the boundary, we have
$W(x)\leq Cd(x)^{-p}$. The one-dimensional Hardy
inequality therefore yields
\[
\int_0^\pi W|v|^p\,dx
\leq C\int_0^\pi |v'|^p\,dx,
\qquad v\in W_0^{1,p}(0,\pi).
\]

In particular, the weighted spectral inequality holds
with a positive constant.

For $a_0>0$, let
\[
u_0(x)=a_0\varphi(x)^{1/\ell}.
\]
We claim that the upper bound in
Corollary~\ref{cor:critical-pme} is attained.

Indeed,
\[
-\left(|\varphi'|^{p-2}\varphi'\right)'
=(p-1)|\cos x|^{p-2}\varphi.
\]
Therefore,
\[
W\varphi^{p-1}
+\left(|\varphi'|^{p-2}\varphi'\right)'
=\varphi^{1/\ell}.
\]
Using the ansatz
\[
u(x,t)=a(t)\varphi(x)^{1/\ell},
\]
we see that \eqref{PME} reduces to
\[
a'(t)=a(t)^{\ell(p-1)},\qquad a(0)=a_0.
\]
Consequently,
\[
a(t)=
\left(a_0^{1-\ell(p-1)}
-(\ell(p-1)-1)t\right)^{-1/(\ell(p-1)-1)}.
\]
The corresponding maximal existence time is
\begin{equation}\label{exact-time-pme}
T_{\max}=
\frac{a_0^{1-\ell(p-1)}}{\ell(p-1)-1}.
\end{equation}

Since $W\varphi^{p-1}$ is bounded, we have
$Wf(u)\in L^2(\Omega\times(0,T))$ for every
$0<T<T_{\max}$. Moreover, $W\varphi^p$ is integrable,
so that the additional assumption in
Lemma~\ref{lem:pme_energy_ineq}\textnormal{(ii)}
is satisfied.

Multiplying the equation for $\varphi$ by $\varphi$
and integrating by parts, we obtain
\[
\int_0^\pi\left(W\varphi^p-|\varphi'|^p\right)\,dx
=\int_0^\pi\varphi^{1+1/\ell}\,dx.
\]
Hence,
\[
\int_0^\pi\left(Wu_0^{p\ell}
-|(u_0^\ell)'|^p\right)\,dx
=a_0^{p\ell}\int_0^\pi\varphi^{1+1/\ell}\,dx,
\]
while
\[
\int_0^\pi u_0^{\ell+1}\,dx
=a_0^{\ell+1}\int_0^\pi\varphi^{1+1/\ell}\,dx.
\]
Substitution into Corollary~\ref{cor:critical-pme}
gives precisely \eqref{exact-time-pme}.
Thus, the multiplicative constant in the critical-power
lifespan estimate is optimal over the class of
admissible weighted problems.
\end{ex}
\begin{cor}[Decay estimates]\label{cor:decay-pme}
Under the assumptions of Theorem~\ref{app thm2},
suppose that $\beta<\lambda$ and that there exists
a constant $C_0>0$ such that
\begin{equation}\label{coercivity-pme}
\int_\Omega V|\nabla_{\mathcal L}v|^p\,dz
\geq C_0
\left(\int_\Omega |v|^{(\ell+1)/\ell}\,dz\right)^{
\frac{p\ell}{\ell+1}}
\end{equation}
for every $v\in S_{V,W}^{1,p}(\Omega)$.

Then, for every $t\in[0,T_{\max})$,
\[
\int_\Omega u^{\ell+1}(z,t)\,dz
\leq
\begin{cases}
Ce^{-\delta t},&p=2,\ \ell=1,\\[2mm]
C(1+t)^{-\frac{\ell+1}{p\ell-\ell-1}},
&p\ell>\ell+1,
\end{cases}
\]
where $C,\delta>0$ depend only on the initial datum
and the structural parameters.
\end{cor}

\begin{proof}
Set
\[
Y(t):=\int_\Omega u^{\ell+1}(z,t)\,dz,
\qquad r:=\frac{p\ell}{\ell+1}.
\]
By the proof of Theorem~\ref{app thm2} and
\eqref{coercivity-pme}, we obtain
\[
Y'(t)\leq-\delta Y(t)^r,
\qquad
\delta=(\ell+1)C_0
\left(1-\frac{\beta}{\lambda}\right)>0.
\]
If $r=1$, then
\[
Y(t)\leq Y(0)e^{-\delta t}.
\]
If $r>1$ and $Y(0)>0$, integration yields
\[
Y(t)\leq
\left(Y(0)^{1-r}+\delta(r-1)t\right)^{-1/(r-1)}.
\]
Since
\[
\frac1{r-1}=\frac{\ell+1}{p\ell-\ell-1},
\]
the desired estimate follows.
The case $Y(0)=0$ follows from the monotonicity of $Y$.
\end{proof}

\begin{rem}
Condition \eqref{coercivity-pme} holds, for example,
whenever $W\geq w_0>0$ almost everywhere in $\Omega$.
Indeed, H\"older's inequality and
\eqref{spectral-assumption} give
\[
\int_\Omega V|\nabla_{\mathcal L}v|^p\,dz
\geq\lambda w_0|\Omega|^{1-\frac{p\ell}{\ell+1}}
\left(\int_\Omega |v|^{(\ell+1)/\ell}\,dz\right)^{
\frac{p\ell}{\ell+1}}.
\]
\end{rem}

\section{Nonlinear pseudo-parabolic equation}\label{sec pseudo-parabolic}

In this section, we investigate finite-time blow-up and global existence
of nonnegative weak solutions to a nonlinear pseudo-parabolic equation.
As in the previous section, we begin by introducing the relevant energy
space and the notion of a weak solution. Set
\[
S_{\mathcal L,0}^{1,2}(\Omega)
:=\overline{C_0^\infty(\Omega)}^{\|\cdot\|_{S_{\mathcal L,0}^{1,2}}},
\]
where
\[
\|v\|_{S_{\mathcal L,0}^{1,2}}^2:=
\int_\Omega\left(|v|^2+|\nabla_{\mathcal L}v|^2\right)\,dz.
\]
The associated inner product is
\[
(u,v)_{S_{\mathcal L,0}^{1,2}}:=
\int_\Omega
\left(uv+\nabla_{\mathcal L}u\cdot\nabla_{\mathcal L}v\right)\,dz.
\]

\begin{defn}
A nonnegative function $u(z,t)$ is called a weak solution of the problem \eqref{PPE} on $\Omega \times (0, T)$ if
\begin{align*}
u &\in L^{\infty}(\Omega \times(0,T))
\cap L^p\left(0,T;S_{V,W}^{1,p}(\Omega)\right)
\cap L^{\infty}\left(0,T;S_{\mathcal L,0}^{1,2}(\Omega)\right),
\\
u_t &\in L^2\left(0,T;S_{\mathcal L,0}^{1,2}(\Omega)\right),\;
Wf(u)\in L^2(\Omega\times(0,T)),
\end{align*}
and
\[
u(\cdot,t)\to u_0
\quad\text{in }S_{\mathcal L,0}^{1,2}(\Omega)
\quad\text{as }t\downarrow0.
\]
Moreover, for all
\[
\psi\in
L^p\left(0,T;S_{V,W}^{1,p}(\Omega)\right)
\cap
L^2\left(0,T;S_{\mathcal L,0}^{1,2}(\Omega)\right),
\]
it holds that
\begin{multline}\label{def eq weak ppe}
\int_0^T \int_\Omega \left(u_\tau \psi + \nabla_\mathcal{L} u_\tau \cdot \nabla_\mathcal{L} \psi \right) dz d\tau
+ \int_0^T \int_\Omega V(z)|\nabla_\mathcal{L} u|^{p-2}\nabla_\mathcal{L} u \cdot \nabla_\mathcal{L} \psi dz d\tau
\\= \int_0^T \int_\Omega W(z)f(u)\psi \, dz d\tau.
\end{multline} 
\end{defn}

Throughout this section, we write
\begin{equation}\label{potential-ppe}
F(s):=\int_0^s f(r)\,dr.
\end{equation}

\begin{lem}\label{lem:ppe_energy_ineq}
Let $u$ be a nonnegative weak solution of
\eqref{PPE} on $(0,T)$ with
\[
u_0\in L^\infty(\Omega)
\cap S_{V,W}^{1,p}(\Omega)\cap S_{\mathcal L,0}^{1,2}(\Omega).
\]
For part \textnormal{(ii)}, assume additionally that
\[
\int_\Omega WF(u_0)\,dz<\infty.
\]
Then $t\mapsto\|u(t)\|_{S_{\mathcal L,0}^{1,2}}^2$ is absolutely continuous
on $[0,T]$. Moreover,

\noindent\textnormal{(i)} for every $t\in[0,T]$,
\begin{align*}
&\frac12\left(\|u(t)\|_{S_{\mathcal L,0}^{1,2}}^2-\|u_0\|_{S_{\mathcal L,0}^{1,2}}^2\right)\\
&\qquad=
\int_0^t\int_\Omega
\left[-V|\nabla_{\mathcal L}u|^p+Wuf(u)\right]\,dz\,d\tau,
\end{align*}

\noindent\textnormal{(ii)} for almost every $t\in(0,T)$,
\begin{align*}
\int_0^t\|u_\tau\|_{S_{\mathcal L,0}^{1,2}}^2\,d\tau
&\leq\frac1p\int_\Omega V
\left(|\nabla_{\mathcal L}u_0|^p
-|\nabla_{\mathcal L}u(t)|^p\right)\,dz\\
&\quad+\int_\Omega
W\bigl(F(u(t))-F(u_0)\bigr)\,dz.
\end{align*}
\end{lem}

\begin{proof}[\textbf{Proof of Lemma \ref{lem:ppe_energy_ineq}}]
Fix $t\in(0,T)$ and take $\psi(z,\tau)
=
u(z,\tau)\chi_{(0,t)}(\tau)$ in the weak formulation \eqref{def eq weak ppe}. Then
\begin{align*}
&\int_0^t\int_{\Omega}
\left(
u_\tau u+
\nabla_{\mathcal{L}}u_\tau\cdot\nabla_{\mathcal{L}}u
\right)\,dz\,d\tau
+
\int_0^t\int_{\Omega}
V(z)|\nabla_{\mathcal{L}}u|^p\,dz\,d\tau
\\
&\qquad=
\int_0^t\int_{\Omega}
W(z)u f(u)\,dz\,d\tau.
\end{align*}
Since
\[
u_\tau u+
\nabla_{\mathcal{L}}u_\tau\cdot\nabla_{\mathcal{L}}u
=
\frac12
\left(
u^2+|\nabla_{\mathcal{L}}u|^2
\right)_\tau,
\]
integration over $(0,t)$ gives part \textnormal{(i)}.

For part \textnormal{(ii)}, extend $u$ to negative times by setting

$u(\tau)=u_0$ for $\tau<0$. Define
\[
D_hu(\tau):=\frac{u(\tau)-u(\tau-h)}{h}.
\]
Using $\psi=D_hu\,\chi_{(0,t)}$ as a test function
in \eqref{def eq weak ppe}, we obtain
\begin{align*}
&\int_0^t (u_\tau,D_hu)_{S_{\mathcal L,0}^{1,2}}\,d\tau\\
&\quad+
\int_0^t\int_\Omega
V|\nabla_{\mathcal L}u|^{p-2}
\nabla_{\mathcal L}u\cdot\nabla_{\mathcal L}D_hu
\,dz\,d\tau\\
&=
\int_0^t\int_\Omega Wf(u)D_hu\,dz\,d\tau.
\end{align*}

By convexity, for $0<h<t$,
\begin{align*}
&\int_0^t (u_\tau,D_hu)_{S_{\mathcal L,0}^{1,2}}\,d\tau\\
&\quad+
\frac{1}{ph}
\int_{t-h}^t\int_\Omega V
\left(|\nabla_{\mathcal L}u(\tau)|^p
-|\nabla_{\mathcal L}u_0|^p\right)\,dz\,d\tau\\
&\leq
\int_0^t\int_\Omega Wf(u)D_hu\,dz\,d\tau.
\end{align*}

Since $u\in H^1(0,T;S_{\mathcal L,0}^{1,2}(\Omega))$, we have
$D_hu\to u_t$ strongly in $L^2(0,t;S_{\mathcal L,0}^{1,2}(\Omega))$.
Passing to the limit as $h\downarrow0$ and applying
the Lebesgue differentiation theorem, we obtain,
for almost every $t\in(0,T)$,
\begin{align*}
&\int_0^t\|u_\tau\|_{S_{\mathcal L,0}^{1,2}}^2\,d\tau
+\frac1p\int_\Omega V
\left(|\nabla_{\mathcal L}u(t)|^p
-|\nabla_{\mathcal L}u_0|^p\right)\,dz\\
&\qquad\leq
\int_0^t\int_\Omega Wf(u)u_\tau\,dz\,d\tau\\
&\qquad=
\int_\Omega W\bigl(F(u(t))-F(u_0)\bigr)\,dz.
\end{align*}
This completes the proof.
\end{proof}

\subsection{Blow-up solutions of the nonlinear pseudo-parabolic equation}

\begin{thm}\label{app thm3}
Let $p\geq2$, let $\Omega\subset\mathbb R^N$ be
a bounded domain, and suppose that the nonnegative
weights $V,W$ satisfy \eqref{spectral-assumption}
for some $\lambda>0$.

Assume that
\begin{equation}\label{cond1 BP_1_PPE}
\alpha F(s)\leq sf(s)+\beta s^p+\alpha\theta,
\qquad s>0,
\end{equation}
where $F$ is defined in \eqref{potential-ppe} and

\[
\alpha\geq p,\qquad \alpha>2,\qquad
0\leq\beta\leq\lambda\frac{\alpha-p}{p},
\qquad\theta\geq0.
\]
If $\theta>0$, assume additionally that
$W\in L^1(\Omega)$.

Let $u_0\geq0$ satisfy
\[
u_0\in L^\infty(\Omega)
\cap S_{V,W}^{1,p}(\Omega)
\cap S_{\mathcal L,0}^{1,2}(\Omega)
\]
and
\[
J(0):=
\int_\Omega W(F(u_0)-\theta)\,dz
-\frac1p\int_\Omega V|\nabla_{\mathcal L}u_0|^p\,dz>0,
\]
where the initial energy is finite.

Let $u$ be a nonnegative local weak solution of
\eqref{PPE} on its maximal interval of existence $[0,T_{\max})$.

Then $T_{\max}<\infty$ and
\begin{equation}\label{improved-ppe-time}
T_{\max}\leq\frac{\|u_0\|_{S_{\mathcal L,0}^{1,2}}^2}{\alpha(\alpha-2)J(0)}.
\end{equation}
\end{thm}

\begin{rem}
Taking $V=W=1$, $p=2$, and choosing the
Baouendi--Grushin gradient from
Example~\ref{ex-grushin}, we recover the structural blow-up conditions previously
established by the second author of the present paper
\cite[Theorem~1]{dukenbayeva2025global}.

Theorem~\ref{app thm3} extends this setting to
weighted $p$-Laplacian-type diffusion generated by
general degenerate vector fields.

Writing $q=\alpha/2>1$, the time-integrated
concavity argument used in
\cite[Theorem~1]{dukenbayeva2025global}
gives, in the corresponding unweighted
Baouendi--Grushin setting, the upper bound
\[
\frac{q}{(\sqrt q-1)^2}
\frac{\|u_0\|_{S_{\mathcal L,0}^{1,2}}^2}{2\alpha J(0)}.
\]
The right-hand side of \eqref{improved-ppe-time}
is smaller by the multiplicative factor
\[
\frac{\sqrt q-1}{q(\sqrt q+1)}<1.
\]
Consequently, as in the porous medium case,
the right-hand side of \eqref{improved-ppe-time}
is less than one tenth of the corresponding
concavity bound for every $q>1$.

For $p=2$, the corresponding pseudo-parabolic
equation on stratified Lie groups was studied in
\cite[Theorem~3.1]{ruzhansky2023global}.
For $p>2$, the equation considered there involves
a nonlinear regularization of the time derivative,
whereas \eqref{PPE} retains the linear regularization
term $\mathcal L u_t$.

In the Euclidean case with a power reaction, related
blow-up and decay results were obtained by Wu, Yang
and Gao \cite{wu2024blow}.
\end{rem}

\subsection{Global existence of solutions of the nonlinear pseudo-parabolic equation}

\begin{thm}\label{global existence thm ppe}
Let $p\geq2$, and let
$\Omega\subset\mathbb R^N$ be a bounded domain.
Suppose that the nonnegative weights $V,W$ satisfy
\eqref{spectral-assumption} for some $\lambda>0$.

Assume that
\begin{equation}\label{eq cond global}
sf(s)\leq\beta s^p,\qquad s>0,
\end{equation}
where $0\leq\beta\leq\lambda$.

Let $u_0\geq0$ satisfy
\[
u_0\in L^\infty(\Omega)
\cap S_{V,W}^{1,p}(\Omega)
\cap S_{\mathcal L,0}^{1,2}(\Omega),
\]
and let $u$ be a nonnegative local weak solution
of \eqref{PPE} on its maximal interval
$[0,T_{\max})$.

Then, for every $t\in[0,T_{\max})$,
\begin{align}\label{global-dissipation-ppe}
&\|u(t)\|_{S_{\mathcal L,0}^{1,2}}^2
+2\left(1-\frac{\beta}{\lambda}\right)
\int_0^t\int_\Omega V|\nabla_{\mathcal L}u|^p\,dz\,d\tau
\nonumber\\
&\qquad\leq \|u_0\|_{S_{\mathcal L,0}^{1,2}}^2.
\end{align}

If, in addition, the solution satisfies the
continuation criterion
\begin{equation}\label{blowup criterion ppe}
T_{\max}<\infty
\quad\Longrightarrow\quad
\limsup_{t\uparrow T_{\max}}
\|u(t)\|_{S_{\mathcal L,0}^{1,2}}^2=\infty,
\end{equation}
then $T_{\max}=\infty$.
\end{thm}
\begin{rem}
The lifespan estimate \eqref{improved-ppe-time}
and the dissipation estimate
\eqref{global-dissipation-ppe} hold independently
of the continuation criterion
\eqref{blowup criterion ppe}.
When this criterion is available, finite maximal
lifespan implies unboundedness of the $S_{\mathcal L,0}^{1,2}(\Omega)$-norm,
while boundedness of this norm guarantees global
existence.
\end{rem}

As in the porous medium case, the optimal weighted
Poincar\'e constant plays a distinguished role when
the reaction and diffusion terms have the same
homogeneity.

\begin{cor}[Critical power reaction]
\label{cor:critical-ppe}
Let $p>2$, suppose that
$0<\lambda_{V,W}<\infty$, and let
\[
f(s)=cs^{p-1},\qquad s\geq0,
\]
where $c>0$. Let $u_0\geq0$ satisfy
\[
u_0\in L^\infty(\Omega)
\cap S_{V,W}^{1,p}(\Omega)\cap S_{\mathcal L,0}^{1,2}(\Omega).
\]

\begin{enumerate}[label=\textnormal{(\roman*)}]
\item If $c\leq\lambda_{V,W}$, then every nonnegative
local weak solution satisfies
\[
\|u(t)\|_{S_{\mathcal L,0}^{1,2}}^2
\leq\|u_0\|_{S_{\mathcal L,0}^{1,2}}^2
\]
throughout its interval of existence. In particular,
the solution is global whenever
\eqref{blowup criterion ppe} holds.

\item If
\[
c\int_\Omega Wu_0^p\,dz
>\int_\Omega V|\nabla_{\mathcal L}u_0|^p\,dz,
\]
which necessarily implies $c>\lambda_{V,W}$,
then every nonnegative local weak solution has
finite maximal existence time and satisfies

\[
T_{\max}\leq
\frac{\|u_0\|_{S_{\mathcal L,0}^{1,2}}^2}
{(p-2)\displaystyle\int_\Omega
\left(cWu_0^p-V|\nabla_{\mathcal L}u_0|^p\right)\,dz}.
\]
\end{enumerate}
\end{cor}

\begin{proof}
Part \textnormal{(i)} follows from
Theorem~\ref{global existence thm ppe}.

For part \textnormal{(ii)}, we have
\[
F(s)=\frac{c}{p}s^p.
\]
Taking $\alpha=p$ and $\beta=\theta=0$
in Theorem~\ref{app thm3}, we obtain
\[
J(0)=\frac1p\int_\Omega
\left(cWu_0^p-V|\nabla_{\mathcal L}u_0|^p\right)\,dz>0.
\]
The desired estimate follows directly from
\eqref{improved-ppe-time}.
\end{proof}

\begin{ex}[Sharpness of the lifespan estimate]
\label{ex:sharp-ppe}
Let $\Omega=(0,\pi)$, $\mathcal L=\Delta$, $V=1$,
$p>2$, and $\varphi(x)=\sin x$. Define
\[
W(x):=
\bigl(2+(p-1)|\cos x|^{p-2}\bigr)
\varphi(x)^{2-p}
\]
and take
\[
f(s)=s^{p-1},\qquad s\geq0.
\]
The weight satisfies $W(x)\leq Cd(x)^{-p}$,
where $d(x)=\min\{x,\pi-x\}$.
Thus, the one-dimensional Hardy inequality implies
\eqref{spectral-assumption} for some $\lambda>0$.

Since
\[
\varphi-\varphi''=2\varphi
\]
and
\[
W\varphi^{p-1}
+\left(|\varphi'|^{p-2}\varphi'\right)'
=2\varphi,
\]
the function
\[
u(x,t)=a(t)\varphi(x)
\]
solves \eqref{PPE} provided that
\[
a'(t)=a(t)^{p-1},\qquad a(0)=a_0>0.
\]
Consequently,
\[
a(t)=
\left(a_0^{2-p}-(p-2)t\right)^{-1/(p-2)}
\]
and
\begin{equation}\label{exact-time-ppe}
T_{\max}=\frac{a_0^{2-p}}{p-2}.
\end{equation}

Since $W\varphi^{p-1}$ is bounded, we have
$Wf(u)\in L^2(\Omega\times(0,T))$ for every
$0<T<T_{\max}$. Moreover, $W\varphi^p$ is integrable,
so that the additional assumption in
Lemma~\ref{lem:ppe_energy_ineq}\textnormal{(ii)}
is satisfied.

Furthermore, integration by parts gives
\[
\int_0^\pi\left(W\varphi^p-|\varphi'|^p\right)\,dx
=\int_0^\pi(\varphi^2+|\varphi'|^2)\,dx.
\]
It follows that
\[
\frac{\|u_0\|_{S_{\mathcal L,0}^{1,2}}^2}
{(p-2)\displaystyle\int_0^\pi
\left(Wu_0^p-|u_0'|^p\right)\,dx}
=\frac{a_0^{2-p}}{p-2}.
\]

Thus, equality holds in the lifespan estimate of
Corollary~\ref{cor:critical-ppe}, demonstrating
the optimality of its multiplicative constant over
the admissible weighted class.
\end{ex}
\begin{cor}[Decay estimates]\label{cor:decay-ppe}
Under the assumptions of
Theorem~\ref{global existence thm ppe}, suppose that
$\beta<\lambda$ and that
\[
\int_\Omega V|\nabla_{\mathcal L}v|^p\,dz
\geq C_0\|v\|_{S_{\mathcal L,0}^{1,2}}^p
\]
for some $C_0>0$ and every
$v\in S_{V,W}^{1,p}(\Omega)
\cap S_{\mathcal L,0}^{1,2}(\Omega)$.

Then, for every $t\in[0,T_{\max})$,
\[
\|u(t)\|_{S_{\mathcal L,0}^{1,2}}^2
\leq
\begin{cases}
Ce^{-\delta t},&p=2,\\[2mm]
C(1+t)^{-\frac{2}{p-2}},&p>2,
\end{cases}
\]
where $C,\delta>0$ depend only on the initial datum
and the structural parameters.
\end{cor}

\begin{proof}
Setting $Y(t)=\|u(t)\|_{S_{\mathcal L,0}^{1,2}}^2$, the proof of
Theorem~\ref{global existence thm ppe} and the
additional coercivity assumption give
\[
Y'(t)\leq-\delta Y(t)^{p/2},
\qquad
\delta=2C_0\left(1-\frac{\beta}{\lambda}\right)>0.
\]
For $p=2$, this yields
\[
Y(t)\leq Y(0)e^{-\delta t}.
\]
For $p>2$ and $Y(0)>0$, integration gives
\[
Y(t)\leq
\left(Y(0)^{1-p/2}
+\frac{\delta(p-2)}2t\right)^{-2/(p-2)}.
\]
The assertion follows. If $Y(0)=0$, the conclusion
is immediate from the monotonicity of $Y$.
\end{proof}

\section{Proofs}\label{sec proofs}

We now prove the four main theorems, beginning with the porous medium equation. Throughout this section, all differential inequalities
are understood to hold for almost every
$t\in(0,T_{\max})$.

\begin{proof}[Proof of Theorem~\ref{app_thm1}]
Set
\[
Y(t):=\int_\Omega u^{\ell+1}(z,t)\,dz
\]
and
\[
J(t):=
\int_\Omega W(F(u(t))-\theta)\,dz
-\frac1{\ell+1}\int_\Omega V
|\nabla_{\mathcal L}u^\ell(t)|^p\,dz.
\]
Here $F$ is defined by \eqref{potential-pme}.
By Lemma~\ref{lem:pme_energy_ineq}\textnormal{(i)}
and \eqref{cond1 blowup1}, for almost every
$t\in(0,T_{\max})$, we have
\begin{align*}
Y'(t)
&=(\ell+1)\int_\Omega
\left[-V|\nabla_{\mathcal L}u^\ell|^p+Wu^\ell f(u)\right]\,dz\\
&\geq \alpha(\ell+1)J(t)
+(\alpha-\ell-1)\int_\Omega V|\nabla_{\mathcal L}u^\ell|^p\,dz\\
&\quad-\beta(\ell+1)\int_\Omega Wu^{p\ell}\,dz\\
&\geq \alpha(\ell+1)J(t),
\end{align*}
where the last inequality follows from
\eqref{spectral-assumption} and the assumption
on $\beta$.

Define the locally absolutely continuous function
\[
K(t):=J(0)+\frac{p\ell}{\ell+1}
\int_0^t\int_\Omega u^{\ell-1}u_\tau^2\,dz\,d\tau.
\]
Lemma~\ref{lem:pme_energy_ineq}\textnormal{(ii)}
implies that
\[
J(t)\geq K(t)\geq J(0)>0
\]
for almost every $t$. Consequently,
\begin{equation}\label{Y-K-pme}
Y'(t)\geq\alpha(\ell+1)K(t)>0.
\end{equation}
Since $J(0)>0$ implies $u_0\not\equiv0$, we have
$Y(t)\geq Y(0)>0$ throughout the interval of existence.
On the other hand, the Cauchy--Schwarz inequality gives
\begin{align*}
(Y'(t))^2
&=(\ell+1)^2
\left(\int_\Omega u^\ell u_t\,dz\right)^2\\
&\leq(\ell+1)^2Y(t)
\int_\Omega u^{\ell-1}u_t^2\,dz\\
&=\frac{(\ell+1)^3}{p\ell}Y(t)K'(t).
\end{align*}
Combining this estimate with \eqref{Y-K-pme},
we obtain
\[
Y(t)K'(t)
\geq\frac{p\ell\alpha}{(\ell+1)^2}
Y'(t)K(t).
\]

Writing
\[
q:=\frac{p\ell\alpha}{(\ell+1)^2}>1,
\]
we conclude that
\[
\frac{d}{dt}
\left(\frac{K(t)}{Y(t)^q}\right)\geq0.
\]
Hence
\[
K(t)\geq J(0)
\left(\frac{Y(t)}{Y(0)}\right)^q.
\]
Using \eqref{Y-K-pme} once more yields
\[
Y'(t)\geq
\frac{\alpha(\ell+1)J(0)}{Y(0)^q}Y(t)^q.
\]
Integration gives
\[
Y(t)^{1-q}\leq
Y(0)^{1-q}
-(q-1)\frac{\alpha(\ell+1)J(0)}{Y(0)^q}t.
\]
Since the left-hand side is positive throughout
the interval of existence, we obtain
\[
T_{\max}\leq
\frac{Y(0)}{\alpha(\ell+1)(q-1)J(0)}
=
\frac{(\ell+1)Y(0)}
{\alpha\bigl(p\ell\alpha-(\ell+1)^2\bigr)J(0)}.
\]
This completes the proof.
\end{proof}

\begin{proof}[Proof of Theorem~\ref{app thm2}]
Set
\[
Y(t):=\int_\Omega u^{\ell+1}(z,t)\,dz.
\]
By Lemma~\ref{lem:pme_energy_ineq}\textnormal{(i)}
and \eqref{cond1 global1}, we have, for almost
every $t\in(0,T_{\max})$,
\begin{align*}
Y'(t)
&=(\ell+1)\int_\Omega
\left[-V|\nabla_{\mathcal L}u^\ell|^p+Wu^\ell f(u)\right]\,dz\\
&\leq-(\ell+1)\int_\Omega
\left(V|\nabla_{\mathcal L}u^\ell|^p-\beta Wu^{p\ell}\right)\,dz\\
&\leq-(\ell+1)\left(1-\frac{\beta}{\lambda}\right)
\int_\Omega V|\nabla_{\mathcal L}u^\ell|^p\,dz,
\end{align*}
where the last inequality follows from
\eqref{spectral-assumption}.

Integration over $(0,t)$ yields
\eqref{global-dissipation-pme}.
In particular,
\[
Y(t)\leq Y(0),
\qquad 0\leq t<T_{\max}.
\]

If the continuation criterion \eqref{blowup criterion}
holds and $T_{\max}<\infty$, then
\[
\limsup_{t\uparrow T_{\max}}Y(t)=\infty,
\]
which contradicts the preceding estimate.
Therefore, $T_{\max}=\infty$.
\end{proof}

\begin{proof}[Proof of Theorem~\ref{app thm3}]
Set
\[
Y(t):=\|u(t)\|_{S_{\mathcal L,0}^{1,2}}^2,
\qquad
J(t):=
\int_\Omega W(F(u(t))-\theta)\,dz
-\frac1p\int_\Omega V|\nabla_{\mathcal L}u(t)|^p\,dz.
\] Here $F$ is defined by \eqref{potential-ppe}.
By Lemma~\ref{lem:ppe_energy_ineq}\textnormal{(i)}
and \eqref{cond1 BP_1_PPE}, we obtain
\begin{align*}
Y'(t)
&=-2\int_\Omega V|\nabla_{\mathcal L}u|^p\,dz
+2\int_\Omega Wuf(u)\,dz\\
&\geq2\alpha J(t)
+\frac{2(\alpha-p)}p\int_\Omega V|\nabla_{\mathcal L}u|^p\,dz\\
&\quad-2\beta\int_\Omega Wu^p\,dz\\
&\geq2\alpha J(t),
\end{align*}
where we used \eqref{spectral-assumption}.

Define
\[
K(t):=J(0)+\int_0^t\|u_\tau\|_{S_{\mathcal L,0}^{1,2}}^2\,d\tau.
\]
Lemma~\ref{lem:ppe_energy_ineq}\textnormal{(ii)}
implies
\[
J(t)\geq K(t)\geq J(0)>0
\]
for almost every $t$. In particular,
\begin{equation}\label{Y-K-ppe}
Y'(t)\geq2\alpha K(t)>0.
\end{equation}
Since $J(0)>0$, we have $Y(t)\geq Y(0)>0$.
By the Cauchy--Schwarz inequality in $S_{\mathcal L,0}^{1,2}(\Omega)$,
\[
(Y'(t))^2
=4(u,u_t)_{S_{\mathcal L,0}^{1,2}}^2
\leq4Y(t)K'(t).
\]
Combining this with \eqref{Y-K-ppe}, we obtain
\[
Y(t)K'(t)\geq\frac{\alpha}{2}Y'(t)K(t).
\]
Therefore,
\[
\frac{d}{dt}
\left(\frac{K(t)}{Y(t)^{\alpha/2}}\right)\geq0.
\]
Hence,
\[
K(t)\geq J(0)
\left(\frac{Y(t)}{Y(0)}\right)^{\alpha/2}.
\]
Consequently,
\[
Y'(t)\geq
\frac{2\alpha J(0)}{Y(0)^{\alpha/2}}
Y(t)^{\alpha/2}.
\]
Since $\alpha>2$, integration yields
\[
Y(t)^{1-\alpha/2}
\leq Y(0)^{1-\alpha/2}
-\frac{\alpha(\alpha-2)J(0)}
{Y(0)^{\alpha/2}}t.
\]
The positivity of the left-hand side implies
\[
T_{\max}\leq
\frac{Y(0)}{\alpha(\alpha-2)J(0)}.
\]
This proves \eqref{improved-ppe-time}.
\end{proof}

\begin{proof}[Proof of Theorem~
\ref{global existence thm ppe}]
Set
\[
Y(t):=\|u(t)\|_{S_{\mathcal L,0}^{1,2}}^2.
\]
By Lemma~\ref{lem:ppe_energy_ineq}\textnormal{(i)}
and \eqref{eq cond global}, we obtain
\begin{align*}
Y'(t)
&=-2\int_\Omega V|\nabla_{\mathcal L}u|^p\,dz
+2\int_\Omega Wuf(u)\,dz\\
&\leq-2\int_\Omega
\left(V|\nabla_{\mathcal L}u|^p-\beta Wu^p\right)\,dz\\
&\leq-2\left(1-\frac{\beta}{\lambda}\right)
\int_\Omega V|\nabla_{\mathcal L}u|^p\,dz,
\end{align*}
where the last inequality follows from
\eqref{spectral-assumption}.

Integration yields \eqref{global-dissipation-ppe}.
In particular,
\[
Y(t)\leq Y(0),
\qquad 0\leq t<T_{\max}.
\]
If the continuation criterion
\eqref{blowup criterion ppe} holds and $T_{\max}<\infty$,
then
\[
\limsup_{t\uparrow T_{\max}}Y(t)=\infty.
\]
This contradicts the preceding estimate.
Hence $T_{\max}=\infty$.
\end{proof}

\section*{Acknowledgements}

The authors would like to thank Amir Zhangirbayev for fruitful
discussions and valuable comments.

\bibliographystyle{alpha}
\bibliography{citation}

@article{di2020some,
  author  = {Di, Huafei and Chen, Lin and Song, Zefang},
  title   = {Some Results on Blow-up Phenomenon for
             Nonlinear Porous Medium Equations with
             Weighted Source},
  journal = {European Journal of Pure and Applied Mathematics},
  volume  = {13},
  number  = {3},
  pages   = {645--662},
  year    = {2020},
  doi     = {10.29020/nybg.ejpam.v13i3.3768}
}

@article{li2003blow,
  author  = {Li, Yuxiang and Xie, Chunhong},
  title   = {Blow-up for {$p$}-Laplacian parabolic equations},
  journal = {Electronic Journal of Differential Equations},
  volume  = {2003},
  number  = {20},
  pages   = {1--12},
  year    = {2003}
}

@article{wu2024blow,
  author  = {Wu, Xiulan and Yang, Xiaoxin and Gao, Yanchao},
  title   = {Blow-up and decay for a class of
             pseudo-parabolic equation with
             {$p$}-Laplacian operator and nonlinearity source},
  journal = {Journal of Mathematical Analysis and Applications},
  volume  = {538},
  number  = {2},
  pages   = {128408},
  year    = {2024},
  doi     = {10.1016/j.jmaa.2024.128408}
}

@article{greiner1979fundamental,
  title={A fundamental solution for a nonelliptic partial differential operator},
  author={Greiner, P. C.},
  journal={Canad. J. Math.},
  volume={31},
  number={5},
  pages={1107--1120},
  year={1979},
  publisher={Cambridge University Press}
}

@article{cossetti2025unified,
  title={A unified approach to {H}ardy-type inequalities with {B}essel pairs},
  author={Cossetti, L. and D'Arca, L.},
  journal={arXiv preprint arXiv:2511.10039},
  year={2025}
}

@article{apseit2025sharp,
  title={Sharp remainder of the ${L}^{p}$-{P}oincar\'e inequality for {B}aouendi--{G}rushin vector fields},
  author={Apseit, K. and Yessirkegenov, N. and Zhangirbayev, A.},
  journal={arXiv preprint arXiv:2507.01681},
  year={2025}
}

@article{philippin2006remarks,
  title={Some remarks on the asymptotic behaviour of the solutions of a class of parabolic problems},
  author={Philippin, G. A. and Proytcheva, V.},
  journal={Math. Methods Appl. Sci.},
  volume={29},
  number={3},
  pages={297--307},
  year={2006}
}

@article{messaoudi2002note,
  title={A note on blow up of solutions of a quasilinear heat equation with vanishing initial energy},
  author={Messaoudi, S. A.},
  journal={J. Math. Anal. Appl.},
  volume={273},
  number={1},
  pages={243--247},
  year={2002}
}

@article{chung2017condition,
  title={A new condition for blow-up solutions to discrete semilinear heat equations on networks},
  author={Chung, S. Y. and Choi, M. J.},
  journal={Comput. Math. Appl.},
  volume={74},
  number={12},
  pages={2929--2939},
  year={2017}
}

@article{chung2018condition,
  title={A new condition for the concavity method of blow-up solutions to $p$-{L}aplacian parabolic equations},
  author={Chung, S. Y. and Choi, M. J.},
  journal={J. Differential Equations},
  volume={265},
  number={12},
  pages={6384--6399},
  year={2018}
}

@article{barenblatt1952unsteady,
  title={On some unsteady motions of a fluid and a gas in a porous medium},
  author={Barenblatt, G. I.},
  journal={Prikl. Mat. Mekh.},
  volume={16},
  pages={67--78},
  year={1952}
}

@article{zhao1993existence,
  title={Existence and nonexistence of solutions for $u_t = \operatorname{div}(|\nabla u|^{p-2}\nabla u) + f(\nabla u, u, x, t)$},
  author={Zhao, J. N.},
  journal={J. Math. Anal. Appl.},
  volume={172},
  number={1},
  pages={130--146},
  year={1993},
  publisher={Elsevier}
}

@article{ball1977remarks,
  title={Remarks on blow-up and nonexistence theorems for nonlinear evolution equations},
  author={Ball, J. M.},
  journal={Quart. J. Math.},
  volume={28},
  number={4},
  pages={473--486},
  year={1977}
}

@article{levine1973nonexistence,
  title={Some nonexistence and instability theorems for solutions of formally parabolic equations of the form ${P}u_t = -{A}u + \mathcal{F}(u)$},
  author={Levine, H. A.},
  journal={Arch. Ration. Mech. Anal.},
  volume={51},
  number={5},
  pages={371--386},
  year={1973}
}

@article{fisher1937wave,
  title={The wave of advance of advantageous genes},
  author={Fisher, R. A.},
  journal={Ann. Eugenics},
  volume={7},
  number={4},
  pages={355--369},
  year={1937}
}

@article{kolmogorov1937etude,
  title={\'{E}tude de l'\'{e}quation de la diffusion avec croissance de la quantit\'{e} de mati\`{e}re et son application \`{a} un probl\`{e}me biologique},
  author={Kolmogorov, A. and Petrovsky, I. and Piscounov, N.},
  journal={Bull. Univ. \'{E}tat Moscou},
  pages={1--25},
  year={1937}
}

@book{barenblatt1996scaling,
  title={Scaling, self-similarity, and intermediate asymptotics: dimensional analysis and intermediate asymptotics},
  author={Barenblatt, G. I.},
  number={14},
  year={1996},
  publisher={Cambridge University Press}
}

@article{pattle1959diffusion,
  title={Diffusion from an instantaneous point source with a concentration-dependent coefficient},
  author={Pattle, R.},
  journal={Quart. J. Mech. Appl. Math.},
  volume={12},
  number={4},
  pages={407--409},
  year={1959}
}

@incollection{zeldovich1950theory,
  title={Towards a theory of heat conduction with thermal conductivity depending on the temperature},
  author={Zel'dovich, Ya. B. and Kompaneets, A. S.},
  booktitle={Collection of Papers Dedicated to 70th Anniversary of A. F. Ioffe},
  pages={61--72},
  year={1950},
  publisher={Izd. Akad. Nauk SSSR}
}

@incollection{dibenedetto2011degenerate,
  title={Degenerate and singular parabolic equations},
  author={DiBenedetto, E. and Gianazza, U. and Vespri, V.},
  booktitle={Harnack's Inequality for Degenerate and Singular Parabolic Equations},
  pages={23--55},
  year={2012},
  publisher={Springer}
}

@book{dibenedetto1993degenerate,
  title={Degenerate parabolic equations},
  author={DiBenedetto, E.},
  year={1993},
  publisher={Springer-Verlag}
}

@book{vazquez2006smoothing,
  title={Smoothing and decay estimates for nonlinear diffusion equations},
  author={V{\'a}zquez, J. L.},
  series={Oxford Lecture Series in Mathematics and its Applications},
  volume={33},
  year={2006},
  publisher={Oxford University Press},
  note={Equations of porous medium type}
}

@book{zeldovich2002physics,
  title={Physics of shock waves and high-temperature hydrodynamic phenomena},
  author={Zel'dovich, Y. B. and Raizer, Y. P.},
  year={2002},
  publisher={Courier Corporation}
}

@article{gurtin1977diffusion,
  title={On the diffusion of biological populations},
  author={Gurtin, M. E. and {MacCamy}, R. C.},
  journal={Math. Biosci.},
  volume={33},
  number={1-2},
  pages={35--49},
  year={1977}
}

@article{ding2016blowup,
  title={Blow-up and global solutions for a class of nonlinear reaction diffusion equations under Dirichlet boundary conditions},
  author={Ding, J. and Hu, H.},
  journal={J. Math. Anal. Appl.},
  volume={433},
  number={2},
  pages={1718--1735},
  year={2016},
  publisher={Elsevier}
}

@article{levine1974nonexistence,
  title={Nonexistence theorems for the heat equation with nonlinear boundary conditions and for the porous medium equation backward in time},
  author={Levine, H. A. and Payne, L. E.},
  journal={J. Differential Equations},
  volume={16},
  pages={319--334},
  year={1974}
}

@article{levine1974some,
  title={Some nonexistence theorems for initial-boundary value problems with nonlinear boundary constraints},
  author={Levine, H. A. and Payne, L. E.},
  journal={Proc. Amer. Math. Soc.},
  volume={46},
  number={2},
  pages={277--284},
  year={1974}
}

@article{bandle1998blowup,
  title={Blow-up in diffusion equations: a survey},
  author={Bandle, C. and Brunner, H.},
  journal={J. Comput. Appl. Math.},
  volume={97},
  number={1--2},
  pages={3--22},
  year={1998},
  publisher={Elsevier}
}

@article{dukenbayeva2025global,
  title={Global existence and blow-up of solutions to pseudo-parabolic equation for {B}aouendi-{G}rushin operator},
  author={Dukenbayeva, A.},
  journal={Open Math.},
  volume={23},
  number={1},
  pages={20250144},
  year={2025},
  publisher={De Gruyter}
}

@article{jabbarkhanov2025global,
  title={Global {E}xistence, {B}low-Up, and {A}symptotic {B}ehavior for {K}irchhoff Type {E}quations with {F}ractional {L}aplacian},
  author={Jabbarkhanov, K.},
  journal={J. Math. Sci.},
  volume={291},
  number={1},
  pages={26--37},
  year={2025},
}

@article{jabbarkhanov2025blow,
  title={Blow-up phenomena for porous medium equation driven by the fractional $p$-sub-{L}aplacian},
  author={Jabbarkhanov, K. and Toleukhanov, A.},
  journal={AIMS Math.},
  volume={10},
  number={6},
  pages={13498--13511},
  year={2025}
}

@article{sabitbek2024global,
  title={Global existence and blow-up of solutions to the double nonlinear porous medium equation},
  author={Sabitbek, B. and Torebek, B. T.},
  journal={Discrete Contin. Dyn. Syst.},
  volume={44},
  number={3},
  pages={743--767},
  year={2024}
}

@article{ruzhansky2023global,
  title={Global existence and blow-up of solutions to porous medium equation and pseudo-parabolic equation, {I}. {S}tratified groups},
  author={Ruzhansky, M. and Sabitbek, B. and Torebek, B.},
  journal={Manuscripta Math.},
  volume={171},
  number={3},
  pages={377--395},
  year={2023},
  publisher={Springer}
}

@book{vazquez2007porous,
  title={The porous medium equation: mathematical theory},
  author={V{\'a}zquez, J. L.},
  year={2007},
  publisher={Oxford university press}
}

@book{muskat1938flow,
  title={The flow of homogeneous fluids through porous media},
  author={Muskat, M.},
  year={1937},
  publisher={McGraw-Hill}
}

@article{leibenzon1930motion,
  title={The motion of a gas in a porous medium. {C}omplete Works, {V}ol. 2, {A}cad},
  author={Leibenzon, L. S.},
  journal={Sciences URSS, Moscow (Russian)},
  volume={63},
  pages={8--9},
  year={1930}
}

@article{dukenbayeva2024global,
  title={Global existence and blow-up of solutions to porous medium equation for {B}aouendi-{G}rushin operator},
  author={Dukenbayeva, A.},
  journal={arXiv preprint arXiv:2405.13225},
  year={2024}
}

@article{suragan2023sharp,
  title={Sharp remainder of the {P}oincar{\'e} inequality for {B}aouendi--{G}rushin vector fields},
  author={Suragan, D. and Yessirkegenov, N.},
  journal={Asian-Eur. J. Math.},
  volume={16},
  number={03},
  pages={2350041},
  year={2023},
  publisher={World Scientific}
}

@article{shaimerdenov2026sharp,
  title={Sharp remainder formulae for general weighted {H}ardy and {R}ellich type inequalities for $1 < p < \infty$},
  author={Shaimerdenov, Y. and Yessirkegenov, N. and Zhangirbayev, A.},
  journal={arXiv preprint arXiv:2603.02381},
  year={2026}
}

\end{document}